\documentclass[11pt]{article}
\usepackage[T1]{fontenc}
\usepackage[utf8]{inputenc}
\usepackage{lmodern}
\usepackage{microtype}
\usepackage[american]{babel}
\usepackage{csquotes}
\usepackage[a4paper,margin=2.5cm]{geometry}
\usepackage{graphicx}
\usepackage[style=numeric,sorting=nyt,sortcites=true,maxbibnames=7,minbibnames=7]{biblatex}
\renewbibmacro*{date}{%
  \iffieldundef{origyear}
    {\printdate}
    {\printorigdate\addspace\printtext[parens]{\printdate}}}
\usepackage[font=small,labelfont=bf,margin=1em]{caption}
\usepackage{xcolor}
\definecolor{linkblue}{HTML}{1F3A7A}
\usepackage[colorlinks=true,citecolor=linkblue,linkcolor=linkblue,urlcolor=black]{hyperref}

\title{Widening Mathematics: On the Two Foci of Mathematics in the Age of AI}
\author{%
  Raffaele Marco Carbone\\
  {\small Antonianum University, Rome, Italy}
  \and
  Marco D'Ambra\\
  {\small LUISS Quantum \& AI Lab,}\\
  {\small LUISS Guido Carli University, Rome, Italy}}
\date{}

\begin{document}
\maketitle

\begin{abstract}
It seems that a new pattern has been settling in mathematics: results obtained with AI models are announced together with a formal version for proof assistants, while academics and experts struggle reading the proofs and understanding them.
Terence Tao describes this as a transition from scarcity to abundance of proofs.
The ensuing debates---whether technical, institutional or epistemological---mostly seek new shared values and practices, while barely touching a prior unexpressed question: what mathematics is.
We suggest thinking of mathematics as an ellipse with two foci.
One focus, production, cares about expanding the corpus of formalized knowledge.
Another focus, understanding, cares about appropriating and reinterpreting it for peers in mathematics or in other disciplines, for society and for the generations to come.
We propose a brief historical summary to argue that, for centuries, the two foci coincided in practice: mathematics looked like a circle with the humans at its center.
Mathematical formalism, developed at the beginning of the modern era to free the human mind from calculation, opened the way to separating the two foci, which nonetheless remained almost overlapped.
AI pulls the foci clearly apart.
Mathematics does not split into two disciplines: it can be described as one curve, with two visibly distinguished foci.
More precisely, we argue that mathematical objects exist on the trajectory drawn by the two foci: their mode of being requires two distinct and equally legitimate kinds of work, each with its own felicity conditions.
\end{abstract}

\section{Overview}\label{sec:overview}

AI is clearly transforming mathematics.
Conjectures that resisted the efforts of generations of mathematicians are receiving AI-assisted solutions, and proofs are checked by machines line by line.
A discipline in which a major result could take decades or centuries to be found now receives results faster than anyone can read and make sense of them.
Leading mathematicians have begun to ask whether the goals of AI companies and those of mathematicians are still aligned.

A common pattern seems to be emerging: a new result is announced; a code-verifiable version of it is made available for proof assistants such as Lean, despite the fact that the way those assistants work is not well understood by the majority of mathematicians; in the meanwhile, mathematical experts of the result's field start reading the complete proof, in order to validate and understand it in the old-fashioned but still established way.
Most confusingly, it's often hard to attribute the result clearly to an author.
Terence Tao (1975-), a Fields Medalist and one of the most prominent living mathematicians, has stated in \cite{tao2026age} that we are facing the transition from an epoch of scarcity to an epoch of abundance of mathematical proofs, which breaks the current and established ways in which the mathematical community is historically organized.

The mathematical community has not been inert, providing some of the most clear-headed takes regarding the ongoing transition.
The current debate has been set on different planes: a technical plane (questioning what AI is really capable of, with respect to humans), an institutional plane (questioning how academia should treat AI-generated results), and an epistemological plane (questioning whether a proof generated by AI and code-verified should be treated as mathematical truth).
Dealing with such planes, contributions to the debate (such as \cite{tao2026age,alper2026leiden,severe2026,ahm2026}) tend to focus on the problem of establishing new shared values and practices of the mathematical community, if not just preserving current ones.
We claim that establishing shared values and practices is only one part of the problem, the other being answering a somewhat unexpressed question, regarding the very meaning of mathematical research as a human practice.
Such meaning indeed comes to the mathematicians of all times as a heritage received from the millenary tradition of past generations, which each generation has to (re)interpret and pass to the future ones.

Over the centuries, mathematicians have questioned the meaning of mathematics multiple times in many different ways, coming to specific answers that have deeply shaped current values and practices in a way that is often underestimated.
As for the object of the current article, we briefly recall where mathematical formalism---the same formalism that LLMs and proof verifiers now handle so confidently---comes from.
It is---roughly speaking---a great invention of the mathematicians from the XVI and XVII centuries (Viète, Descartes, Leibniz, among others), introduced with the very aim of freeing mathematicians themselves from the burden of tedious calculations, while establishing at the same time a shared practice of verification.
This program led over time to the shared conviction that doing mathematics is mainly about producing formal sentences that can be ideally verified by any other mathematician by just applying the correct rules for the sign manipulation, while leaving the discussion about the meaning of those sentences to the informal knowledge shared by the mathematical community.
That is a notable solution to the question of what it means for humans to do mathematics; however brilliant and fruitful, such an answer happens to be no longer sustainable for the living mathematical community nowadays---given the very evidence that this community is experiencing extreme automation of thought as a problem, rather than a liberation, and the informal knowledge about the meaning of new results struggles to keep up with them.
We need to dive deeper into the questions of what mathematics is and why humans do it, if we aim to establish new shared grounds for what the discipline is meant to be and how its goals should be pursued.
As for this article, we will also recall that among the most recent academics to raise such questions was Alexander Grothendieck, one of the most relevant mathematicians of the XX century, who in \cite{grothendieck} denounced what he called the ``distrust'' and ``interdict'' toward the non-formal part of mathematical work as a main issue for the mathematical community in his time.

At the same time, when addressing such questions, mathematicians could benefit from ideas coming from other disciplines, philosophy in particular.
Philosophy of technology has provided a lot of fruitful insights to understand the issues coming from massive mechanization and automation of the present times.
For the sake of this article, we will refer to the notable work of Bernard Stiegler (1952-2020) and the distinction, set out in \cite{stiegler2010}, between \emph{hypomnesis} (namely, the technical externalization of memory onto external supports) and \emph{anamnesis} (the active work of rethinking and regaining a living memory).
Mathematics could benefit from this distinction: the discipline deals continuously with exteriorized knowledge as much as with re-appropriated knowledge.
We claim that mathematics could be thought of as an ellipse with two foci, corresponding to two kinds of work that mathematical objects require.
The mode of being of such objects follows precisely the trajectory drawn by the two: their form can be replicated and deferred as far as possible, while their understanding is always local and present.
We call \emph{production} the focus aimed at expanding the corpus of formalized knowledge of mathematical objects; its activities include stating, proving and verifying, in all their different meanings.
We call \emph{understanding} the focus on individual and collective appropriation and reinterpretation of their knowledge.
Appropriating and reinterpreting also means being able to draw from this knowledge implications which are relevant for other academics, for society, and the whole living, human community.

Each focus has its own felicity conditions.
Production succeeds when anyone can retrace the correctness of the path taken, regardless of its relevance to any broader vision.
Understanding succeeds when the gesture that makes formal progress possible is appropriated and can be carried into new, unexplored contexts.
Mathematics as a whole lives in the movement drawn by the two.
For centuries, the two foci almost coincided, and mathematics looked like a circle with the humans at its center---a central position that was perceived as natural, due to the scarcity of technical or automated means to produce formal results, and that was transcribed in the established practices of the mathematical community.
The use of LLMs in mathematical production pulls the two foci apart, and current techniques power one far more than the other.
We claim that, far from impoverishing mathematics, this distancing allows us to see that both foci are not only legitimate but should also coexist synergistically for the increase of human knowledge.

Finally, a word on method.
The structure of this paper mirrors the path of its two authors.
We both come from pure mathematics, with a PhD in algebraic geometry.
We also share an interest in a more philosophical understanding of mathematics and in the current technological developments.
The paper is therefore deliberately hybrid, taking arguments from the history of mathematics as well as from the current philosophical debate about technology.
Although we are aware of the scholarly debates surrounding the philosophers and mathematicians we draw on, we cannot discuss such debates in depth.
We use their ideas as a vocabulary for trying to make sense of what we see happening in mathematics today.
Other important issues, such as the relationship between academia and big tech companies, the concentration of computing resources, or the opacity of proprietary models, lie beyond the scope of this paper; while discussion of such topics is decisive, we believe that the mathematical community should also take a stance on the usage of AI models themselves---for example, if powerful models were developed within academia in the future.
Lastly, without making this paper about our personal views, we should state one conviction openly: we are convinced that AI itself is not a threat to mathematics but a resource for it.
We sincerely believe this transition should be met with both confidence and responsibility.
Embracing the change can allow mathematicians to take relevant positions to shape the future while rethinking mathematics and making it grow even larger, beyond limits that the present moment is showing.

\section{Terence Tao: Math 2.0 and the cognitive Copernican revolution}\label{sec:tao}

In this section, we consider the eminent position of Terence Tao, winner of the Fields Medal in 2006, and one of the most relevant mathematicians currently active, who has also been one of the most active voices within the mathematical community leading the debate and taking a position on the usage of AI in mathematical activity.
We will recall his ideas and try to take them further.

A starting point of Tao's considerations in \cite{tao2026age} is a historical parallel between the present time and the beginning of the 20th century, when the foundational crisis of mathematics unfolded.
Such a period, observes Tao, ended up with a clear and standardized grounding framework for the mathematical activity, which turned out to be highly automatable.
Similarly, according to Tao, we are dealing with a foundational crisis of values and practices that compels mathematicians to rethink ``goals, objectives, and values of our mathematical community''.
Tao's analysis is focused on the plane of values and practices, so his proposal is restricted to discussing the ways to accept mathematical contributions, or to reward or to attribute results.
This way, we claim that deeper questions regarding the very nature of mathematical knowledge and the nature of mathematical truths are only touched upon, despite them being actually the ones raised by the present issues.

The heart of Tao's diagnosis lies in Goodhart's law, in the formulation popularized by \cite{strathern1997}: ``When a measure becomes a target, it ceases to be a good measure''.
In Tao's argumentation, the goals of mathematics---solving problems, building theories, understanding the world, training students and building community---have been historically mostly aligned with each other, so that solving hard problems could serve as a measure and a proxy for all the others.
In this context, according to Tao, the usage of AI tools is particularly likely to trigger Goodhart's law for two independent reasons.
The first is technical: generative AI optimizes the appearance of a satisfactory output rather than the property that the output itself is supposed to indicate.
The second is economic: the AI industry rewards achievements that can be measured and quoted, which are precisely the metrics mathematicians currently use as proxies.
As a result, the goals of mathematics may drift apart.
Solutions to hard problems can now be obtained with much less effort, while understanding within the mathematical community falls behind.
This drift shows up, for instance, in the fact that a correct solution to a famous problem may now add little to human understanding, because it does not come from the slow sedimentation of related results.

Going deeper in the analysis, \cite{tao2026age} breaks down the practice of problem solving within the mathematical community, showing that it has historically been made up of a sequence of practices: generating a proof (``generation''); verifying it before publishing (``verification''); writing it up clearly (``exposition''); publishing it in a relevant paper (``publication''); allowing other mathematicians to read and digest it (``digestion''); and finally, inserting the result and its proof as part of the established theory in that field (``canonicalization'').
Among these practices, only the first (generation) has historically been considered an explicit goal for mathematical professionals, encouraged by academic metrics; the others were left implicit.
In the era of proof abundance, the first two steps do not come with the others automatically, leading to an imbalance between production (generation and verification) and understanding (exposition, publication, digestion and canonicalization).

Another relevant distinction made by Tao is the one between the effort to give an answer to an open question, and what is learned in the attempt to find such an answer.
The two historically came together; nowadays, a powerful AI, when not used under the guidance of an expert, separates the two: answers to open questions come with low effort, while little or nothing may really be actively learned in the act of producing such answers.
We can see a concrete example of such a perspective in Tao's comments after the recent events of 2026; on October 6, 2026, OpenAI made public, at once, the AI-generated proofs for 722 open problems; according to \cite{tao2026scifri}, such publication has ``the outward markings of an achievement, but it has none of the substance''.

Trying to restore this balance, \cite{tao2026age} draws a conclusion: a result whose authors are not able to explain in an expert-level talk should not be published, because a proof that no human can explain is incomplete, even if verified.
From this prescription we can infer the underlying assumption that a mathematical result should be considered as such only when it passes through an active act of understanding by a human; in this view, a formal statement or result that nobody can explain should not be properly considered mathematics.

In this spirit, \cite{tao2026math20} called on mathematicians to plan for transitioning to the new era of ``Math 2.0'', where the research frontier will still be expanded, while focusing less on solving open problems and more on other aspects of the discipline that are treated as minor in the current practice.
In this new era, an ``experimental mathematics'' will be possible too, conducting ``population surveys'' on large data-sets of results produced and verified by automated agents.
An example is given by the Equational Theories Project: a group of mathematicians, aided by automated solvers, has settled over 22 million small statements in algebra through a crowdsourced collaboration.
Nobody has examined all the statements individually, but what is relevant is the global picture that emerges from the whole of them (see \cite{bolan2025etp}).

In \cite{crockett2026}, interviewed by the Los Angeles Review of Books, Tao has described the path between the past and the future era by using two axes: the one of human understanding and the one of AI usage.
Traditional mathematics until today, namely Math 1.0, was a long climb along the first axis.
Using AI to only prove new results, without understanding, produces a movement parallel to the second axis.
The direction of ``Math 2.0'' is the one that moves along the two axes together.
In this direction, mathematicians of the future will become ``interpreters of results, rather than just raw generators of results''.
Tao's two axes recall what we are proposing to consider as the two foci of mathematics, but they are drawn along the line between human and AI rather than along an intrinsically bifocal idea of mathematics.

Tao has described the transition from Math 1.0 to Math 2.0 by also using a historical paradigm.
In \cite{tao2026heroes}, interviewed by Numberphile, he talked about the end of the ``romantic era'' of mathematics, which was also an ``age of heroes'', toward an ``industrial era'' where mathematics becomes a large-scale social work, organized in big groups, as happens in other sciences.
In the age of heroes, both foci were carried forward by the same person, so that in practice they almost overlapped: producing a new, relevant proof was usually possible only by a mathematician sacrificing his whole life to the deep understanding of extremely complicated mathematics, mostly alone.
The industrial era described by Tao dissolves this coincidence at its very root: in a big and well-formalized research project, everybody will produce a small part of something that nobody fully understands in its entirety.

\begin{figure}[ht]
\centering
\includegraphics[width=0.8\textwidth]{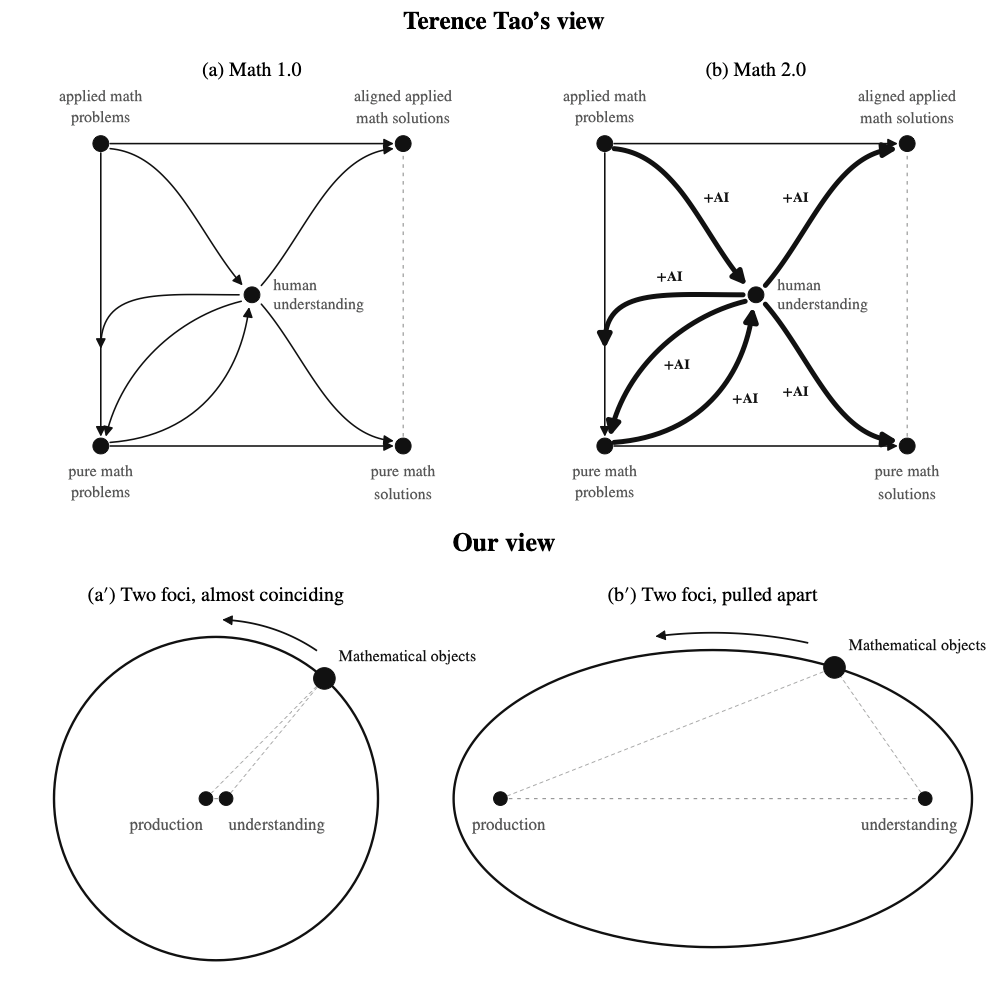}
\caption{Top: Tao's ``Math 2.0'', in which human understanding is at the center and AIs are involved in all transformations around it. Bottom: our proposal, in which the two foci of mathematics, production and understanding, previously almost coincided in a circle (a$'$) and now clearly move apart into an ellipse (b$'$). Mathematical objects are transformed by both foci, where humans and AI can take different, hopefully synergistic, roles.}
\label{fig:views}
\end{figure}

Tao's proposal, while recognizing the distinction between generation of results and understanding, makes a clear case for the priority of human understanding in what we should consider as part of mathematics.
A proof that no human can explain is considered by him incomplete, even if formally verified; the mathematical community, in his view, should make an effort in rearranging its practices to keep human understanding at the center.
This implies a preference for the focus of (human) understanding over the focus of (machine or human) production, which is considered secondary in the essence of the discipline.
In our proposal, we want to better emphasize that AI irreversibly changes the way we experience mathematics as a discipline, leading us toward a deeper understanding of it as a discipline with two foci.
Interestingly, Tao himself seems to move in this direction in \cite{taogreene2026}, where the present moment is described as a ``cognitive Copernican revolution'': for millennia, human intellect was thought to be the center of the intellectual universe, but now ``we have this planet of AIs''.
In that contribution, Tao challenges the idea that humans are definitively at the center of the cognitive domain of reality.
Our proposal tries to give a better shape to how we should think of mathematics, once this cognitive revolution is recognized (see Figure~\ref{fig:views}).

\section{Insights from the History of Mathematics}\label{sec:history}

Despite being currently urgent, the question about the relation between production and understanding of mathematical results is not really new in the history of mathematics.
At least since the modern age, mathematicians have invented and dealt with increasingly complex ways to produce results that could possibly anticipate or overcome the human capability of understanding.
On closer inspection, the present crisis is notably the result of a research program proudly initiated and undertaken by the first generations of modern mathematicians, which deeply shaped culture and institutions within the mathematical community until the present day.
Evidence of this is the fact that, long before the advent of AI, the issue of the relationship between production and understanding was critically discussed by outstanding mathematicians, leading them to conclusions that are not different from the ones discussed nowadays.
It would be beyond the scope of this article to provide an extended review of such a debate in the history of mathematics; we limit ourselves to presenting some key ideas from two relevant interpreters of such a tradition, namely Gottfried Wilhelm von Leibniz (1646-1716) and Alexander Grothendieck (1928-2014).

Leibniz's mathematical works range from calculus to binary arithmetic, determinants and the first idea of an analysis situs.
He is best known for having developed the differential and integral calculus independently of Newton; what matters here, however, is the conception of mathematics behind it.
Compared with Newton's, his approach was less grounded in physical intuition and placed more emphasis on notation: following a path opened earlier by Viète and Descartes, he saw that a well-chosen system of symbols could help to produce new results through the mere manipulation of signs.
The calculus is the most prominent outcome of this idea: ``\emph{Nihil aliud enim est Calculus, quam operatio per characteres, quae non solum in quantitatibus, sed et in omni alia ratiocinatione locum habet}'' (``Calculus is nothing else than an operation through characters {[}symbols{]}, which has a place not only in quantities but also in any other reasoning'') \cite[p.~462, letter to Tschirnhaus, May 1678]{leibniz1859}.
Thanks to his calculus, complex arguments involving geometrical intuitions were directly replaced by a precise manipulation of signs, which greatly reduces the labor of thought (\emph{labor cogitandi}) needed in discovering the desired result: ``\emph{In signis spectanda est commoditas ad inveniendum, quae maxima est quoties rei naturam intimam paucis exprimunt et velut pingunt, ita enim mirifice minuitur cogitandi labor. Talia vero sunt signa {[}...{]} quibus problemata saepe difficillima paucis solvo}'' (``In symbols one observes a convenience in discovery, which is greatest when they express in few signs the intimate nature of the thing and, as it were, they picture it; in that way indeed the labor of thought is wonderfully diminished.
Such are the signs through which I often solve the most difficult problems with little'') \cite[p.~455, letter to Tschirnhaus, May 1678]{leibniz1859}.

That was not merely an accident in Leibniz's research program.
Indeed, he was strongly committed to finding a so-called ``\emph{characteristica universalis}'', a universal art for manipulating characters (i.e., formal symbols), in such a way that \emph{all} reasoning could be reduced to calculation.
We have explicit traces of this program in his writings:

\begin{quote}
\emergencystretch=2em
``\emph{Et comme j'ay eu le bonheur de perfectionner considerablement l'art d'inventer ou analyse des Mathematiciens, j'ay commencé à avoir certaines vues toutes nouvelles, pour reduire tous les raisonnemens humains à une espece de calcul, qui serviroit à decouvrir la verité, autant qu'il se peut faire ex datis ou par ce qui est donné ou connu}'' (``And since I have had the good fortune of considerably improving the art of discovery, or analysis, of the mathematicians, I began to have certain new views, that is, to reduce all human reasoning to a sort of calculus, which would be of use in discovering a truth in so far as it is possible \emph{ex datis}, i.e. from what is given or known'') \cite[p.~25, letter to the Duke of Hanover, 1690]{leibniz1890}

``\emph{Quando orientur controversiae, non magis disputatione opus erit inter duos philosophos, quam inter duos Computistas. Sufficiet enim calamos in manus sumere sedereque ad abacos, et sibi mutuo (accito si placet amico) dicere: calculemus.}''
(``If controversies were to arise, there would be no more need for disputation between two philosophers than between two calculators.
For it would suffice for them to take their pencils in their hands and to sit down at the abacus, and say to each other (and if they so wish also to a friend called to help): Let us calculate'') \cite[XIV, p.~200]{leibniz1890}
\end{quote}

In his ideas, formal language is like a machine that can be run by human hands with pencil and paper, while humans themselves also become some sort of calculating machines, when using it.
The meaning of the resulting product will later be enacted in the human mind, while running the formalism only requires a weaker form of cognition, called the ``blind'' or ``symbolic'' one: ``\emph{Vocabulis istis (quorum sensus obscure saltem, atque imperfecte menti obversatur) in animo utor loco idearum, quas de iis habeo, quoniam memini me significationem istorum vocabulorum habere, explicationem autem nunc judicio necessariam non esse ; qualem cogitationem cœcam, vel etiam symbolicam appellare soleo, qua et in Algebra, et in Arithmetica utimur, imo fere ubique}'' (``In my mind I use these words (whose meaning appears to the mind only obscurely and imperfectly) in place of the ideas I have of them, because I remember that I possess the meaning of those words, while I judge their explanation to be unnecessary at the moment.
Such thinking I am accustomed to call blind, or also symbolic; we use it in algebra and in arithmetic, and indeed almost everywhere'') \cite{leibniz1684}.

Leibniz thus explicitly distinguished, in principle, the production of a mathematical result from its understanding: the formalism can be run almost blindly, while meaning comes afterward.
For this reason, he could imagine handing the blind part of result production over to a calculating machine; he had already designed one, the \emph{machina arithmetica}, which was able to perform basic operations with natural numbers.
Commenting on his invention, he argued that excellent minds should not waste time, like slaves, on calculations that a machine could carry out by itself; and his ideal program was also to automate the production of formal results.
In practice, for centuries, only numbers could be manipulated by machines to any significant extent, so the distinction remained hidden, as manipulation of formalism was actually performed by the same people or individuals who were later supposed to understand it.
Only AI makes this separation effective and explicit on a much larger scale.

On the other hand, besides being applied in the realm of differential calculus, Leibniz's ideas of automating the production of new results by means of symbols gave a strong inspiration to the development of mathematical logic, that is, to the formalization of logical reasoning, which led, through Frege and Peano, to Hilbert's formalist program.
In the spirit of this program, a certain (if not a whole) replacement of human understanding became indeed highly desirable, leading mathematical tradition in the West to develop the language of formal logic pursuing the ideal that all mathematics could, in principle, be written in such a language, which was capable of producing new results by means of just the manipulation of its symbols, requiring much less or no intuition from mathematicians.
By means of such a replacement, great advantages were possible, such as reducing the conflict of interpretation due to human errors and misunderstandings, or increasing the capability of automated discovery, while freeing the human mind for greater discoveries.

The foundational crisis in the XX century scaled down the ambitions of the formalistic program, but it had a further effect: most mathematicians began to focus only on structures and on the formal relations between objects, axiomatically defined, rather than questioning the nature of mathematical knowledge as a whole.
This tension is visible in the opening pages of Richard Courant and Herbert Robbins's well-known book \cite{courant1941}.
On the one hand, they call mathematics ``an expression of the human mind'' and see ``a great danger in prevailing overemphasis on the deductive-postulational character of mathematics''.
On the other hand, they state that mathematical statements do not concern things in themselves, but only ``interrelations between mathematically undefined objects, and the rules governing operations with them''.
Their answer to the question in the title is argued to be not philosophical: it comes only from the experience itself of doing mathematics.
In their view, the meaning of mathematical objects lies entirely in their mutual relations formalized within the discipline.
The question of what these structures and relations mean was thus left to the subjective interpretation of each mathematician, and was no longer regarded as a matter of mathematical knowledge.

The questions, thus, remained open.
Without giving an account of the complexity of the philosophical debate about the nature of mathematics in the XX century (led mostly, but not only, by philosophers), we stick here to a preeminent position, that of Alexander Grothendieck, one of the greatest mathematicians of the age.
Grothendieck's career was meteoric and turbulent, marked by extraordinary results together with strong positions often contrasting with the rest of the mathematical community.
He was one of the most prolific authors of the century, whose production was fully in line with the structuralist canons advocated by the Bourbaki group, of which he was a member.
Notably, in the second part of his intellectual career, long before the advent of AI, Grothendieck strongly questioned the predominance of formalism in the mathematical practice, which---according to his views---was leading the mathematical community to lose contact with the deep foundations of mathematical knowledge lying in dream, creativity and inner listening to the things.
While recognizing, on the one hand, that building theories and structures by means of formal axioms and logical deduction is an essential part of the mathematical work---just as humans need to build houses to live in---on the other hand he claimed that such constructions lose their significance if they are not explicitly rooted in a collective vision, ultimately emerging from the combination of individual desires and sensibilities of the real mathematicians involved in the research.
This vision, while expressed by linguistic means using also the formal language of mathematics, is much more relevant than single results themselves: ``\emph{Plus encore que ce qu'on appelle les ``théorèmes-clef'' en mathématique, ce sont les points de vue féconds qui sont, dans notre art, les plus puissants outils de découverte -- ou plutôt, ce ne sont pas des outils, mais ce sont les yeux même du chercheur qui, passionnément, veut connaître la nature des choses mathématiques}'' (``Much more than what we call key theorems in mathematics, it is the fertile points of view that, in our art, are the most powerful tools for discovery---or better, they are not tools, but they are the very eyes of the researcher who, passionately, wants to know the nature of mathematical things'') \cite{grothendieck}.

He claimed further that production of results by means of formal manipulation alone, while not of secondary importance, shouldn't obfuscate the main driver of mathematical discovery, which is the unique and unrepeatable desire of each individual mathematician: ``\emph{Désir de connaître et puissance de connaître et de découvrir sont une seule et même chose. Pour peu que nous lui fassions confiance et le suivions, c'est le désir qui nous mène jusqu'au coeur des choses que nous désirons connaître. Et c'est lui aussi qui nous fait trouver, sans même avoir à la chercher, la méthode la plus efficace pour connaître ces choses, et qui convient le mieux à notre personne}'' (``The desire to know and the power to know and discover are one and the same thing.
As long as we trust it and follow it, this desire leads us to the very heart of the things we wish to know.
Furthermore, it is this same desire that enables us to find---without even having to search for it---the most effective method for coming to know these things, a method that is, moreover, the best suited to each of us'') \cite{grothendieck}.

Grothendieck expressed his conception with the help of the Chinese principles named \emph{yin} and \emph{yang}, according to which reality as a whole should be understood by means of dual concepts, co-implicating one another, and with no priority given to one over the other.
Mathematics itself, he claimed, should be understood through the coexistence of \emph{yang} and \emph{yin} approaches: on the \emph{yang} side, it is devoted to deriving solid results to build theories with, by means of axioms and formal deduction, working with clear definitions and focusing on the search for rigorous, infallible proofs; on the \emph{yin} side, it is devoted to making theories grow by penetrating the unknown---discovering new questions as well as new perspectives by means of the mathematician's practice of listening to the voice of things and following the intimate desire for the knowledge of the obscure that inhabits his inner self.

Yang and yin approaches are clearly depicted in the well-known images used by Grothendieck to describe possible approaches to the task of proving a theorem that is still hypothetical.
Following the \emph{yang} side of the discipline, mathematicians could try to prove a theorem by means of brute force: the problem at hand is viewed as a large, hard, smooth nut, and the goal is to reach its interior, by means of striking the shell hard enough and enough times, until the nut breaks.
Following the \emph{yin} side of the discipline, mathematicians could gradually gain a better and better understanding of the problem, like a sea that rises imperceptibly until the nut is submerged and the shell becomes so soft that it can now be opened gently.
While the first approach keeps searching for newer and closer results, assaulting the original problem, the second approach persists in a vague and uncertain terrain, where the mathematicians are focused on the inner listening to the silent voice of things, allowing them to gradually resound with the intimate nature of the problem until they find the right concepts and statements to represent it with formal signs.
This is more a matter of internal feeling and understanding than of producing results.

Note that, in this last example, the key point of the \emph{yang} side is precisely the production of more and more results, even without understanding, while the key point of the \emph{yin} side is to build theories based upon a shared human understanding that rises from an intimate and long-lasting contact with the thing being sought.
Using other images from Grothendieck, the \emph{yang} side is focused on the \emph{formed}, the \emph{definite}, the \emph{precise}, the \emph{coherence}, while the \emph{yin} side is focused on the \emph{unformed, the indefinite, the vague, the vision}.
Nevertheless, \emph{yang} and \emph{yin} should not be split or opposed to one another.
Both aspects, claimed Grothendieck, are necessary and depend on each other in mathematical practice; they appear to be different moments or intertwined parts in the same discipline, or even in the same research activity: ``\emph{Dans mes oeuvres publiées, conformément aux canons du métier de mathématicien, c'est l'aspect yang, l'aspect ``structure'' ou ``logique'' ou ``méthode'', qui est le plus apparent, le plus évident pour le lecteur. Pourtant, je sais bien que ce qui mène et domine dans mon travail, ce qui en est l'âme et la raison d'être, ce sont les images mentales qui se forment au cours du travail pour appréhender la réalité des choses mathématiques''} (``In my published works, in line with the established norms of the mathematical profession, it is the \emph{yang} aspect, the dimension of ``structure'', ``logic'', or ``method'', that is most apparent and most evident to the reader.
Yet, I am well aware that what truly guides and dominates my work, what constitutes its very soul and reason for being, are the mental images that take shape during the process, in order to grasp the reality of mathematical things'') \cite{grothendieck}.

\section{The Two Foci of Mathematics}\label{sec:foci}

A brief look at some salient moments of mathematical history has shown that the distinction between production of formal results and the growth of human vision and understanding is not a new problem, but has rather already been discussed in different historical contexts and addressed with different purposes.
In light of these observations, we believe it is impossible to deny the mathematical consistency of a result obtained through a purely linguistic-formal manipulation, whether it is performed by a human, or by a machine in the absence of human intellectual activity, as long as the derivation rules are applied correctly.
This is because, in the past, we have genuinely called ``mathematics'' what was produced through pure formal serendipity---achievements needing only a possible, deferred noetic effort.
It's a common experience for any mathematician to produce a formally exact proof by merely exploring the syntactic possibilities of the formal language, which is only later followed by a direct effort of comprehension.
Hence, some blurring between production and understanding has always been a part of mathematical practice, facilitated by the technique inherent in formalism long before the advent of generative AI.

At the same time, human noetic activity in mathematics is not entirely focused on the production and understanding of formal language: despite never being entirely detached from formal results, human activity nonetheless transcends mere engagement with them, as it can also be directed to the unformed, through the individual and community process of listening to the things and developing a vision---a point authoritatively made by Grothendieck.
We must therefore accord full mathematical substance also to acts of listening and sense, as well as to acts of sharing a vision: while not yet translatable into formal exactitude, these are fully part of mathematical activity.
In this sense, mathematical understanding can also open itself to engagement with other, non-formal languages, and remain mindful of the question of human meaning and the significance that mathematical production holds for the human community, without losing its nature.
This understanding should be intended as proper mathematical knowledge, and not considered just a matter of philosophers or popularizers of mathematics.

We therefore propose to widen our comprehension of mathematics as an elliptic discipline, drawn with two foci: production and understanding.
By production we mean the focus oriented toward expanding the corpus of formed, verified results by means of defining, stating, proving and verifying.
By understanding we mean the focus oriented toward individual and collective appropriation and reinterpretation, which includes inner listening, digesting, explaining, canonicalizing, building a shared vision among mathematicians, and finally drawing implications which are relevant to other disciplines.
The mode of being of mathematical objects lies on the trajectory drawn by these two foci, and each kind of work has its own felicity conditions.
The felicity condition of production is that anyone can retrace the correctness of the path taken, by human checking or, increasingly, by automated verifiers, independently of its relevance to any broader vision.
The felicity condition of understanding is the appropriation of the gesture that formalism automates: the capacity that allows a mathematician to find an orientation, to sense a direction in tune with the object being understood, and thus to recognize which formal development, among the countless possible ones, is the relevant one, so that the same gesture can be carried into new and unexplored contexts.

Both foci are mathematics in their own right.
Production, even if carried out by machines alone, is no less mathematical for lacking a human hand.
Understanding is not just a matter of learning, nor a comment on mathematics or a view of it from the outside.
Indeed, they both work on mathematical objects and deal with their transformation.
On the one hand, production transforms them explicitly, through definitions, statements and proofs that anybody can follow, whether written in symbolic language or in prose.
On the other hand, understanding transforms them too, even when no new result is produced.
It changes the way mathematical objects are perceived, connected and used.
Using Grothendieck's image, the rising sea never hits the nut: it slowly covers it, until the nut can be opened.
The nut has changed, even if nothing has directly struck it.
What distinguishes the two foci is therefore not whether the mathematical objects are transformed or not, but the felicity condition of the transformation itself.
For production, the transformation must be verifiable by anyone.
For understanding, it must be appropriated.

Looking at each individual mathematical practice (or at a single result), the two foci can apparently come apart: a proof can be produced and checked before anyone understands it, while understanding can be carried out without a formal statement being made.
Looking at the discipline as a whole, these two foci, although distinct, are nevertheless inseparable: together they make mathematics possible.
Note that, from a historical point of view, \emph{mathesis} meant ``learning''.
This learning has always possessed both a semiotic aspect (production) and a noetic aspect (understanding) that go together: understanding is made possible by production, and vice versa.
With the current development of technology we see more clearly that the foci can distantiate, while remaining related to each other.

Since formalism is essentially a technique, just like AI, we shall describe further how the two foci relate to each other by taking concepts from a contemporary philosopher of technology, Bernard Stiegler (1952-2020).
In Stiegler's thought, technicity is co-essential with the human, in a twofold way.
On the one hand, human memory is constantly externalized into technical objects, tools, language, and media; on the other hand, technical tools retroactively define the conditions of possibility for human knowledge itself, so that internalization and recollection of meaning are not possible without externalization and vice versa.
Following Plato's \emph{Phaedrus}, Stiegler calls the externalization of human memory \emph{hypomnesis}, while internalization is called \emph{anamnesis}.
However, distancing himself from Plato's opposition between the two, \cite{stiegler2010} argues that the two processes should not be thought of in opposition, but rather as co-implicating each other, to the point that ``the process of becoming human can be characterized by the appearance of simultaneously hypomnesic and anamnesic \emph{epiphylogenetic memory}: memory that is at once the product of individual epigenetic experience and the phylogenetic support for the accumulation of knowledge that constitutes the intergenerational cultural phylum''.
The two implicate each other through what Stiegler calls a \emph{tension of memory}: hypomnesic objects, being crafted with a future use in mind, are inherently anticipatory; but, on the other hand, they force human consciousness to pause, interpret, and re-engage with past traces, introducing a delay.
Finally, by interpreting these external traces through anamnesis, consciousness projects possibilities forward into the future---creating anticipation again, in a circular movement.
This dynamic, being at the very heart of culture and language itself, is not directly controlled by humans: the human determines technicity, but also technicity determines the human.

Stiegler's ideas---although philosophically complex---help us describe the intertwining between the two foci more precisely.
When humans speak or write mathematics, they externalize.
A first part of this externalization, explicitly recognized as such, is made by steps that anyone can check, whether written in formal language or in prose; these belong to the focus of production, of which formalism is the most complete expression.
A second part, usually only implicitly recognized, consists of images, motivations, conversations---everything that belongs more to the focus of understanding.
When humans internalize mathematics, they again deal with both parts.
Checking a proof step by step is clearly not the same as understanding it, as that also means seeing the idea behind it and why it works.
Production itself, however, ideally needs only the \emph{explicit} part of externalization.
This does not mean that those who produce use only that part, as humans rely on images and intuitions, while AI models do learn from mathematical texts and discussions---including formal and informal statements---and this may help them find a proof.
But what makes the proof valid is only that each step can be checked: validation looks only at the explicit part, and this is all the felicity condition of production requires.

The picture we are proposing aligns with the different views of the authors discussed above.
Mathematics, as a process of externalization, is carried out both by the production of results---as the consequence of a process involving humans and/or machines, as anticipated by Leibniz---and by making explicit what is currently only implicitly recognized, as belonging more to the focus of understanding---like the \emph{rêve interdit} (the forbidden dream) that rigorous writing ``forbids itself to communicate'', as stated in \cite{grothendieck}.
The implicit part appears also in \cite{tao2026age}, when he describes the ``natural friction'' of proofs written by humans: ``an apologetic remark, an unusually careful lemma, a change of notation, a paragraph that has clearly been rewritten several times''.
These small details, when written down, tell the reader where to slow down; otherwise, they are just transmitted as part of the oral knowledge of mathematics.
Their absence does not make a proof less valid: the felicity condition of production does not depend on them.
It only means that the implicit part has to be transmitted in other ways, if it is transmitted at all.
Finally, mathematics, as a process of internalization, is shaped by the whole externalized content allowing the production of more results and the gain of a broader or newer understanding.

Externalization and internalization therefore determine an elliptic process around the two foci in which it is impossible to single out one part at the expense of the other.
Grothendieck preferred the \emph{yin} way for himself, yet he insisted that neither \emph{yin} nor \emph{yang} is better than the other, nor comes first.
They are two moments in tension that call for each other, like the sea and the hammer, two ways of opening the same nut.
The two foci that we are proposing are similarly related.
Moreover, we can see how temporality always plays a role in the interaction between them.
The rise of automated tools for mathematical production was historically carried out as an anticipation and replacement for the labor of thought; humans were able to inscribe the very gesture of logical deduction into the automated technicity of the formal language, which later scaled up thanks to the combination with the digital generation of natural language.
In this bifocal picture, humans may be in control only during a small part of the trajectory, as the increasing capabilities of such tools determine a functional overdetermination.
Humans may be directly responsible for some of the mathematical transformations, while relying on automated verification for many others, being more witnesses and interpreters of the relevant ones.

\section{Conclusions}\label{sec:conclusions}

As the two foci of production and understanding move apart, the circle that mathematics once seemed to be reveals itself as an ellipse.
This is what we mean by \emph{widening mathematics}: recognizing the two foci as part of a single discipline, somewhat broader than we have been used to considering it so far.
Following Tao's idea, we are guided to understand that current mathematical practices must be reshaped to serve what mathematics is about; going beyond him, we propose to see how AI actually transforms the way we understand that discipline, allowing us to take a step further in how we address the question of what mathematics is today.

Leibniz already saw calculus as nothing but an operation through characters, and he separated running the formalism from grasping its meaning.
For him, blind thought was a legitimate way of thinking, one we use ``almost everywhere''.
Today, a machine capable of making new discoveries by means of manipulating symbols exists.
Producing a verified result belongs fully to mathematics, whether or not anyone understands it: it has a value of its own.
Mathematicians may experience such automation as a threat, even though it was born as a promise of freedom.
Recognizing production as one of the two foci may give us back that meaning: as the foci move apart, the ellipse does not break; it grows larger.
The other focus, while not separated, still needs to be recognized on its own.
Grothendieck complained that in published works the \emph{yang} side, formed with structure and logic, is what the reader sees, while the \emph{yin} side, related to the mental images that guide the work, is kept out of sight.
Once understanding is seen as mathematical work on its own, the acts of learning, explaining, digesting and building a vision appear more clearly for what they are: part of mathematics itself, not a preparation for it or a commentary on it.
Individual understanding grows within a shared memory, which lives only as long as a community takes care of it.

Humans are not involved in a contest with machines over who can do what, or who is indispensable.
Following Stiegler, we see that humans and technics shape each other: in some situations, technics is a mere consequence of understanding, but in others technics anticipates and understanding follows with a delay.
This intertwinement between anticipation and delay is not a flaw, but the way knowledge is given to human experience.
This would not change even if, in a utopian or dystopian future, machines were one day able to produce and understand on their own.
As of now, the human is no longer at the ideal center, but the mathematics we speak of will always be the one in which we take part.

\printbibliography

\end{document}